\documentclass[12pt,oneside]{amsart}

\usepackage{amssymb,latexsym}

\usepackage{hyperref}
\hypersetup{
  colorlinks   = true, 
  urlcolor     = blue, 
  linkcolor    = blue, 
  citecolor   = red 
}
\usepackage{anysize}
\marginsize{2cm}{2cm}{2cm}{2cm}

\usepackage[pdftex]{graphicx}

\newtheorem{theorem}{Theorem}[section]

\newtheorem{lemma}[theorem]{Lemma}

\newtheorem{conjecture}[theorem]{Conjecture}
\newtheorem{corollary}[theorem]{Corollary}

\theoremstyle{definition}

\theoremstyle{remark}
\newtheorem{remark}[theorem]{Remark}
\newtheorem{question}[theorem]{Question}

\numberwithin{equation}{section}

\renewcommand{\epsilon}{\varepsilon}
\renewcommand{\phi}{\varphi}
\renewcommand{\kappa}{\varkappa}

\usepackage[pagewise]{lineno}
\title{Ivrii's Conjecture for 3-periodic multidimensional outer billiards}

\author{Anastasiia Sharipova}

\address{Anastasiia Sharipova, Department of Mathematics, Stanford University, Stanford, CA 94305, USA}

\email{sharipova.math@gmail.com}


\begin{document}

\begin{abstract}
We give a proof for 3-periodic Ivrii's conjecture for outer (symplectic) billiards in any even dimension. Moreover, we prove an even stronger statement that any boundary point belongs at most to one 3-periodic trajectory. The proof is purely geometric, and it is also a new proof for the planar case.
\end{abstract}

\maketitle

\section{Introduction}

In \cite{ivrii80} Ivrii showed that Weyl's conjecture \cite{weyl1912} about distributions of eigenvalues of the Laplacian in a domain with a smooth boundary holds if the set of periodic billiard orbits in the domain has measure zero (in the billiard phase space). This assumption holds for convex domains with analytic boundaries, but for non-analytical boundaries this is still an open question.

\begin{conjecture}{(Ivrii,1980)}
    The set of periodic billiard orbits in a domain with a smooth boundary has measure zero.
\end{conjecture}

For a long time, Ivrii's conjecture was proved only for particular periods $n$: for $n = 2$ it is trivial, for $n=3$ it was shown for the planar case by Rychlik \cite{rychlik89}, Stojanov \cite{stojanov91},  Wojtkovski \cite{wojtkovski94} and for higher dimensions by Vorobets \cite{vorobets94}, for $n = 4$ it was proved for the planar case by Glutsyuk and Kudryashov \cite{glutsyuk-kudryashov12}. In addition, Callis \cite{callis22} provided some steps towards disproving Ivrii's conjecture. Recent papers \cite{hexagon:2612.01865v1} and \cite{all_Ivrii_hexagon:2612.02351v1} with the use of AI claimed complete proofs of Ivrii's conjecture for period 5 and for all periods in any dimension respectively. 

Similar natural questions about the measure of the set of periodic orbits in other geometries and for other types of billiards were also studied and historically also called the Ivrii conjecture. In \cite{blumen-kim-nance-zhar} the conjecture was proved for 3-periodic orbits in billiards on the hyperbolic plane and disproved for billiards on the 2-sphere. The conjecture was also studied for complex billiards \cite{glutsyuk-2017} and projective billiards \cite{fierobe20}.

In this paper, we are interested in the Ivrii conjecture for outer (symplectic) billiards in convex domains. For outer billiards there are several results for planar case: $n = 3$ by Tabachnikov and Genin \cite{genin-tabach07}, $n = 3$ and $n = 4$ by Tumanov and Zharnitsky \cite{tuman-zhar06}, for $n = 5$ and $n = 6$ with winding number 2 by Tumanov \cite{tuman20}, and for $n = 2m + 1$ with winding number $m$ and for $n = 2m$ with winding number $m-1$ by the author \cite{sharipova-2025}.

In higher dimensions, outer billiards are well-defined only in even dimensions.  The main result of our paper is the Ivrii conjecture for 3-periodic outer billiards in any even dimensions and also the answer to Question 2.9 of \cite{sharipova-2025}. In a recent paper \cite{albach2026openproblemsbilliardsquantitative} on open problems in billiards multidimensional 3-periodic case is mentioned as one of the next steps to study Ivrii's conjecture for outer billiards.

\begin{theorem}
\label{Thm:3-periodic Ivrii}
    The set of 3-periodic outer billiard orbits for a strictly convex domain with a smooth boundary has measure zero. Moreover, any boundary point of the body belongs at most to one 3-periodic trajectory.
\end{theorem}




\section {Preliminaries and proof of the theorem}

Let $X$ be a convex body in the plane $\mathbb{R}^{2}$. An \emph{outer billiard} maps a point $x$ outside of $X$ to a point $y$ on the tangent line from $x$ to $X$ such that the point of tangency $z$ is a midpoint between $x$ and $y$. There are two tangent lines from $x$, so we always make a choice such that the vector $xy$ has the same direction as an orientation of $\partial X$ at a tangency point. The outer billiard map is an area-preserving twist map of the exterior of $X$ and in case of a smooth strictly convex body it is well-defined at any point. The outer billiard was introduced by Bernhard Neumann \cite{neumann-1958} to study stability problems.


\begin{figure}[h]
    \centering
    \includegraphics[width=55mm]{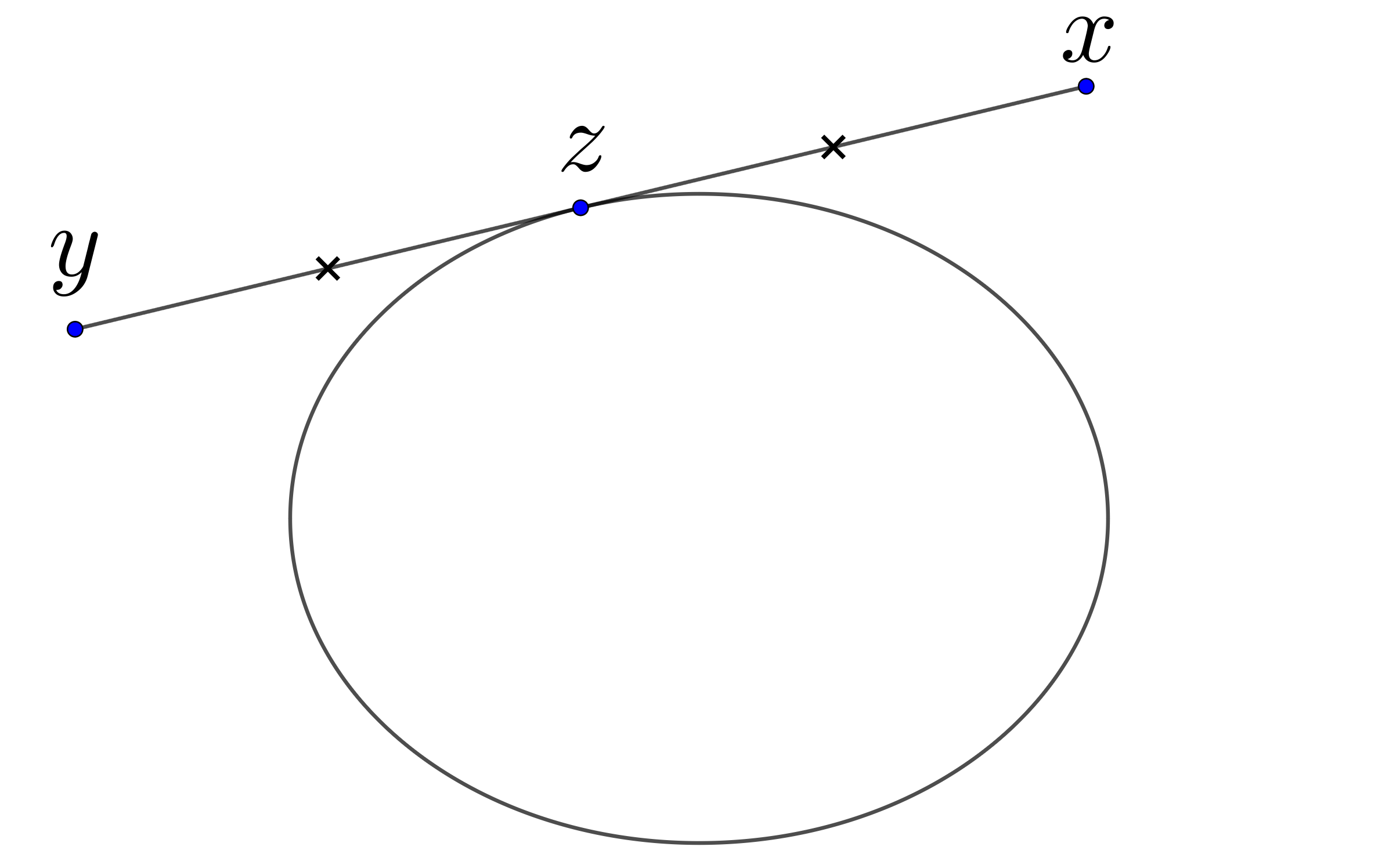}
    \caption{Outer billiard reflection law}
    \label{fig:enter-label}
\end{figure}

To define outer billiards in higher dimensions, one should make a smart choice of tangent lines, since for any exterior point there is a cone of tangent lines. To make it possible, we consider outer billiards only in even-dimensional standard symplectic spaces $(\mathbb R^{2n}, \omega)$. Then at any boundary point $z$ of a convex body $X$ there is a one-dimensional \emph{characteristic} direction $JN_z \subset  \ker \omega|_{T_z\partial X}$, where $N_z$ is an outer normal vector at point $z \in \partial X$ and $J = \begin{pmatrix} 0 & I \\ -I & 0 \end{pmatrix}$ is a standard complex structure. 

In \cite{tabach93} it was shown that for any point $x$ outside of $X$ there is a unique point $z$ on the boundary such that $xz$ is a tangent vector with a characteristic direction. Then one can define an outer billiard map as before mapping $x$ to $y$ on the tangent line with characteristic direction such that the tangency point is a midpoint between $x$ and $y$.


To prove Theorem \ref{Thm:3-periodic Ivrii} we first prove the fact that for any strictly convex body $X$ and any boundary points $z \in \partial X$ there is at most one 3-periodic outer billiard trajectory passing through $z$. Then we explain why this is enough to deduce zero measure of the set of 3-periodic orbits.

\begin{lemma}
\label{lemma}
    For any $z \in \partial X$ there is at most one 3-periodic trajectory passing through $z$.
\end{lemma}

\begin{proof}
    Let $l$ be a tangent line with a tangency point $z_1 = z$ and assume that we have two 3-periodic orbits $(x_1, x_2, x_3)$ and $(x_1', x_2', x_3')$ with tangency points $z_1, z_2, z_3$ and $z_1, z_2', z_3'$, respectively. Denote points such that $x_1$ lies inside segment $z_1x_1'$. Also, denote the vectors $a = x_2z_2$, $b = x_3z_3$, $\epsilon = x_1x_1' = x_2'x_2$, $\delta = z_2z_2'$. See figure \ref{3-periodic_highdim}
    
      Notice that $\epsilon = k(a + b)$ where $k$ is a positive number, $x_3x_3' = 2\delta + \epsilon$ and $z_3z_3' = \delta + \epsilon$.

\begin{figure}[h]
    \centering
    \includegraphics[width=0.8\linewidth]{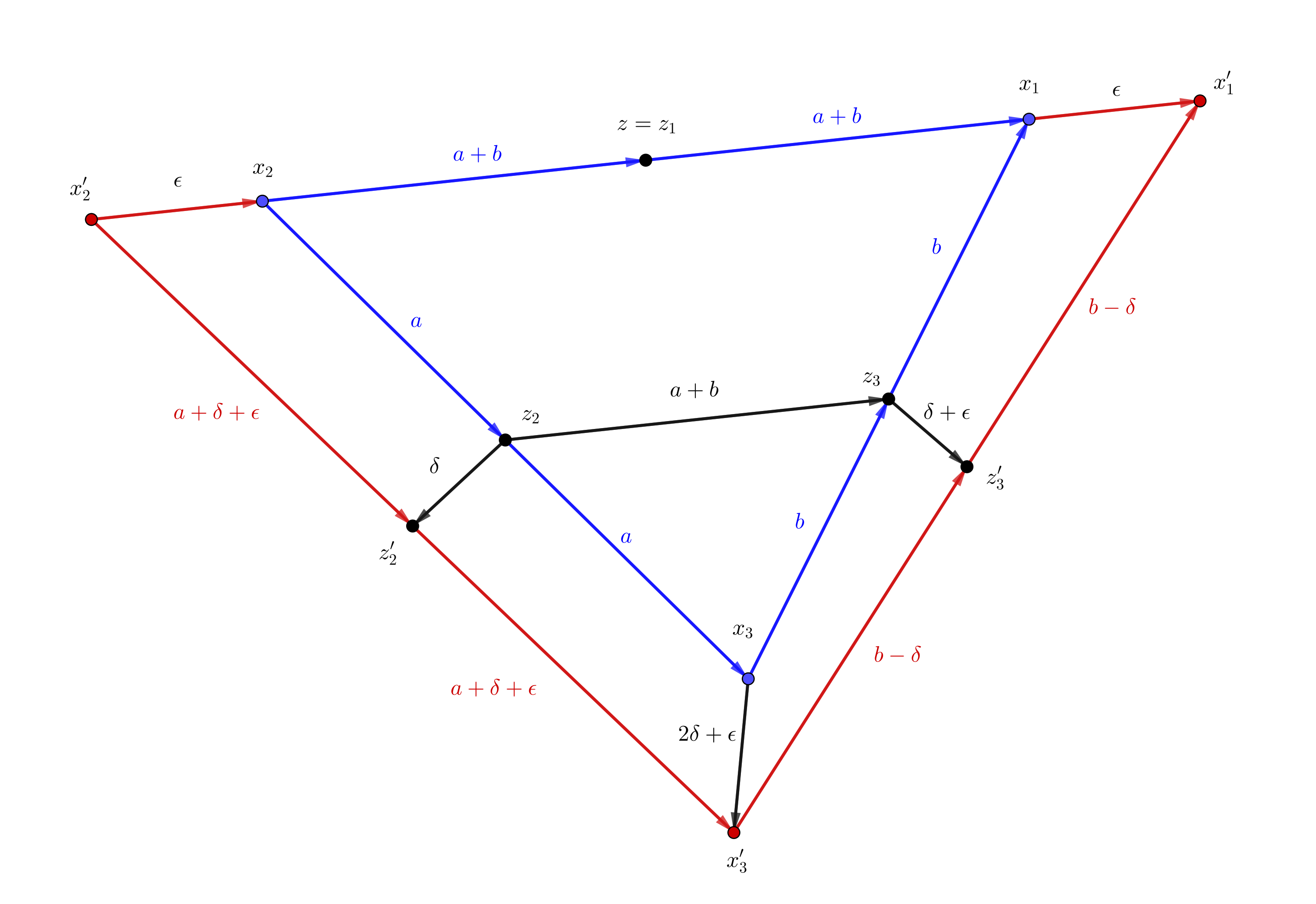}
    \caption{2 three-periodic orbits}
    \label{3-periodic_highdim}
\end{figure}

    By strict convexity and the property of characteristic direction at any point of the boundary 
    $$\omega(\text{characteristic direction},\text{ inner directed vector}) < 0$$
    $$\omega(\text{characteristic direction},\text{ outer directed vector}) > 0$$

Indeed, for a boundary point $z$ and any vector $v$ pointed from it, we can write  
$$\omega(JN_z, v) = N_z^{T}J^TJv = N_z^{T}v$$

So, this is a scalar product of the outer normal vector at the point $z$ and the vector $v$, which is negative for the inner directed vectors and positive for the outer directed vectors.

    Then we can write for the tangency point $z_2$ the inequality:

 $$ \omega(a, a+b) < 0 $$
and immediately get 
\begin{equation}
\label{equation: omega(a,b)< 0}   
  \omega(a, b) < 0 
\end{equation}

since $\omega(a,a) = 0$. Also, for point $z_2$ we have:
\begin{equation}
\label{equation: omega(a, delta) < 0.}   
  \omega(a, \delta) < 0.
\end{equation}
For the tangency point $z_2'$ we have:

     $$\omega(a+\epsilon+\delta, \delta) > 0 $$
Using \ref{equation: omega(a, delta) < 0.} and $\omega(\delta,\delta) = 0$ we get 

$$\omega(\epsilon, \delta)> 0$$
and since $\epsilon = k(a + b)$ this gives us
$$ \omega(a+b, \delta) > 0$$
and using \ref{equation: omega(a, delta) < 0.} we get
\begin{equation}
\label{equation: omega(b, delta) < 0}   
  \omega(b, \delta) > 0
\end{equation}
For the tangency point $z_3$ we have:
$$\omega(b, \delta +\epsilon) < 0$$
Using \ref{equation: omega(b, delta) < 0} we get
$$\omega(b,\epsilon) < 0$$
and since $\epsilon = k(a + b)$ we get
$$\omega(b, a+b) < 0.$$
which finally gives us 
\begin{equation}
    \label{equation: omega(b, a) < 0}
    \omega(b, a) < 0 
\end{equation}
So, we get the contradiction between \ref{equation: omega(a,b)< 0} and \ref{equation: omega(b, a) < 0}.
    
\end{proof}

\begin{remark}
    In \cite{sharipova-2025} it was shown that the same idea works for the 4-periodic planar case and does not work for periods 5 and higher even in the planar case. For period 4 this could be the next question.
\end{remark}

\begin{question}
    Is it possible that for some $z \in \partial X$ there is at least two 4-periodic trajectories passing through $z$?
\end{question}

Now we write a similar corollary as Corollary 2.4 in \cite{sharipova-2025} to get the conclusion of the zero measure.

\begin{corollary}
\label{3-4-per}
    The set of 3-periodic outer billiard orbits for a strictly convex domain in $\mathbb{R}^{2n}$ with a smooth boundary has measure zero. 
\end{corollary}
\begin{proof}
    
     Let $P$ be the set of 3-periodic points and assume, by contradiction, that it has Lebesgue measure $> 0$. There exists a point $x_1 \in P$ such that any neighborhood of $x_1$ intersects $P$ with a positive measure. Since $x_1$ lies outside the domain $X$, consider a tangent line to $\partial X$ going through $x_1$, more precisely, let a point $z \in \partial X$ be such that $T_z\partial X$ contains $x_1$.
   
  Now consider a neighborhood $V$ of $x_1$. For any $z' \in \partial X$, endow $T_{z'}\partial X$ with the one-dimensional Lebesgue measure and consider the intersection $T_{z'}\partial X \cap V$ as a subset of the latter line. If $V$ is sufficiently small, there is a neighborhood $W \subset \partial X$ of $z$ such that the family of sets $(T_{z'} \partial X \cap V)_{z' \in W}$ is a partition of $V$ . According to Fubini's theorem, there is a point $z' \in W$ such that $T_{z'} \partial X \cap V \cap P$ has a non-zero measure as a subset of the line $T_{z'} \partial X$. In particular, $T_{z'} \partial X$ intersects $P$ infinitely many times, which contradicts Lemma \ref{lemma}
   
\end{proof}


\section*{Acknowledgments}
The author thanks Sergei Tabachnikov for drawing our attention to Ivrii's conjecture and useful discussion.

\bibliography{sharipova}

@article{sharipova-2025,
title = {Ivrii's conjecture for some cases in outer and symplectic billiards},
journal = {Discrete and Continuous Dynamical Systems},
volume = {45},
number = {3},
pages = {896-907},
year = {2025},

author = {Anastasiia Sharipova},

}

@article{hexagon:2612.01865v1,
  title={No five-reflective complex analytic planar billiards, and Ivrii's conjecture for period five},
  author={{Vamshi Jandhyala}},
  key={hexagon:2612.01865v1},
  howpublished={Hexagon preprint hexagon:2612.01865v1},
  year={2026},
  
  url={https://hexagonmath.org/2612.01865v1}
}

@article{all_Ivrii_hexagon:2612.02351v1,
  title={Finite-Order Nondegeneracy and Measure-Zero Periodic Trajectories for Smooth Euclidean Billiards},
  author={{Qian Peng} and {Peiwei Wu}},
  key={hexagon:2612.02351v1},
  howpublished={Hexagon preprint hexagon:2612.02351v1},
  year={2026},
  url={https://hexagonmath.org/2612.02351v1}
}

@article{albach2026openproblemsbilliardsquantitative,
      title={Open problems in billiards and quantitative symplectic geometry}, 
      author={Bernhard Albach and Jean-François Barraud and Misha Bialy and Johanna Bimmermann and Ana Chávez Cáliz and Mihai Damian and Lina Deschamps and Umberto Hryniewicz and Vincent Humilière and Boris Khesin and Levin Maier and Agustin Moreno and Alexandru Oancea and Olga Paris-Romaskevich and Alfonso Sorrentino and Serge Tabachnikov},
      year={2026},
      eprint={2602.12896},
      archivePrefix={arXiv},
      primaryClass={math.SG},
      url={https://arxiv.org/abs/2602.12896}, 
}

@article{neumann-1958,
	author = {B. Neumann},
	journal = {Iota},
	pages = {14-18},
	title = {Sharing ham and eggs},
	volume = {1},
	year = {1958}}

@article{glutsyuk-2017,
	author = {A. Glutsyuk},
	journal = {Journal of Geometric Analysis},
	pages = {183-238},
	title = {On 4-reflective complex analytic billiards},
	volume = {27},
	year = {2017}}

@article{blumen-kim-nance-zhar,
	author = {V. Blumen and K. Kim and J. Nance and V. Zharnitsky},
	journal = {International Mathematics Research Notices},
	pages = {5014--5024},
	title = {Three-Period Orbits in Billiards on the Surfaces of Constant Curvature},
	volume = {2012},
	year = {2012}}

@article{callis22,
	author = {Keagan Callis},
	journal = {arXiv:2209.11721},
	title = {Absolutely Periodic Billiard Orbits of Arbitrarily High Order},
	year = {2022}}

@article{fierobe20,
	author = {Corentin Fierobe},
	journal = {arXiv:2005.02012},
	title = {On projective billiards with open subsets of triangular orbits},
	year = {2020}}

@article{tuman20,
	author = {Alexander Tumanov},
	journal = {J Geom Anal},
	pages = {2479--2490},
	title = {Scarcity of periodic orbits in outer billiards},
	volume = {30},
	year = {2020}}

@article{tabach93,
	author = {S. Tabachnikov},
	journal = {Russian Math. Surveys},
	pages = {81--109},
	title = {Dual billiards},
	volume = {48(6)},
	year = {1993}}

@article{stojanov91,
	author = {L. Stojanov},
	journal = {J. Diff. Geom},
	pages = {835--837},
	title = {Note on the periodic points of the billiard},
	volume = {34},
	year = {1991}}

@article{wojtkovski94,
	author = {M. Wojtkovski},
	journal = {J. Diff. Geom},
	pages = {155--164},
	title = {Two applications of Jacobi fields to the billiard ball problem},
	volume = {40},
	year = {1994}}

@article{weyl1912,
	author = {H. Weyl},
	journal = {Math. Ann.},
	pages = {441--479},
	title = {Das asymptotische Verteilungsgesetz der Eigenwerte linearer partieller Differentialgleichungen (mit einer Anwendung auf die Theorie der Hohlraumstrahlung)},
	volume = {71},
	year = {1912}}

@article{genin-tabach07,
	author = {Daniel Genin and Serge Tabachnikov},
	journal = {J. Mod. Dyn.},
	pages = {155--173},
	title = {On configuration spaces of plane polygons, sub-Riemannian geometry and periodic orbits of outer billiards},
	volume = {1},
	year = {2007}}

@article{tuman-zhar06,
	author = {A. Tumanov and V. Zharnitsky},
	journal = {Int. Math. Res. Not.},
	title = {Periodic orbits in outer billiards},
	volume = {2006},
	year = {2006}}

@article{glutsyuk-kudryashov12,
	author = {A. Glutsyuk and Yu. Kudryashov},
	journal = {J. Mod. Dyn},
	pages = {287--326},
	title = {No planar billiard possesses an open set of quadrilateral trajectories},
	volume = {6},
	year = {2012}}

@article{vorobets94,
	author = {Ya. Vorobets},
	journal = {Mat. Notes},
	pages = {455--460},
	title = {On the measure of the set of periodic points of a billiard},
	volume = {55},
	year = {1994}}

@article{ivrii80,
	author = {V. Ja. Ivrii},
	journal = {Funktsional. Anal. i Prilozhen},
	pages = {25--34},
	title = {The second term of the spectral asymptotics for a Laplace-Beltrami operator on manifolds with boundary},
	volume = {14},
	year = {1980}}

@article{rychlik89,
	author = {M. Rychlik},
	journal = {J. Diff. Geom},
	pages = {191--205},
	title = {Periodic orbits of the billiard ball map in a convex domain},
	volume = {30},
	year = {1989}}
\bibliographystyle{abbrv}

\end{document}